\documentclass[11pt,a4paper,reqno]{article}
\usepackage[T1]{fontenc}
\usepackage{lmodern}
\usepackage{amsmath,amssymb,amsthm,mathtools}
\usepackage[a4paper,left=30mm,right=30mm,top=28mm,bottom=29mm,headheight=14pt,headsep=15pt]{geometry}
\usepackage{microtype,booktabs,tikz}
\usepackage[font=small,labelfont=bf,labelsep=quad]{caption}
\usepackage[hidelinks,pdfencoding=auto]{hyperref}
\hypersetup{pdftitle={Recovering the Break Size and Renormalizations of a Circle Map from Return Times},
 pdfauthor={J.Karimov and F.Ibragimova},
 pdfkeywords={circle homeomorphism, derivative jump, first return time, renormalization, continued fractions}}
\numberwithin{equation}{section}
\newtheorem{mainthm}{Theorem}

\newtheorem{theorem}{Theorem}[section]
\newtheorem{lemma}[theorem]{Lemma}
\newtheorem{proposition}[theorem]{Proposition}

\theoremstyle{remark}
\newtheorem{remark}[theorem]{Remark}
\newcommand{\R}{\mathbb R}
\newcommand{\Z}{\mathbb Z}
\newcommand{\T}{\mathbb T}
\newcommand{\PP}{\mathbb P}
\newcommand{\cR}{\mathcal R}
\newcommand{\cP}{\mathcal P}
\newcommand{\cN}{\mathcal N}
\newcommand{\eps}{\varepsilon}
\newcommand{\TV}{\mathrm{TV}}
\newcommand{\doi}[1]{\href{https://doi.org/#1}{\mbox{https://doi.org/#1}}}

\begin{document}
\thispagestyle{plain}
\begin{center}
{\LARGE\bfseries Recovering the Break Size and Renormalizations\\[4pt]
of a Circle Map from Return Times\par}
\vspace{14pt}
{\large Javlon Karimov and Fakhriya Ibragimova\par}
\vspace{5pt}
Turin Polytechnic University in Tashkent\\
{\small 17 Kichik Halqa Yuli, Tashkent 100095, Uzbekistan\\[3pt]
J.Karimov (corresponding author) \quad
\href{mailto:j.karimov@polito.uz}{\texttt{j.karimov@polito.uz}}\\
ORCID \href{https://orcid.org/0000-0002-5075-5060}{0000-0002-5075-5060}}
\end{center}

\begin{abstract}
We study successive returns of a circle homeomorphism to the union
of two consecutive closest-return arcs at a derivative jump. Starting
points are sampled by normalized arclength. Of the two possible
waiting times, write $S$ for the shorter and $L$ for the longer.
We prove that the probability ratio $\Pr(SL)/\Pr(LS)$ tends on
even levels to the square root of the left-to-right derivative ratio
and on odd levels to its reciprocal. This holds for every irrational
rotation number under one-sided $C^2$ regularity. We give an error bound in terms of the modulus of
continuity of the nonlinearity. Adding the
probability that the third wait is short gives explicit fractional-linear
approximations to both return branches.
For eventually periodic continued fractions and $C^{2+\alpha}$ maps,
the three probabilities distinguish all phases of the limiting
renormalization cycle. The return words converge in total variation
even for exponentially growing observation windows. On either side
of the break, the invariant mass of an interval of length $r$ has a
power law with a nonconstant factor periodic in $\log r$. For the
period $(1,2)$ we find the unique nontrivial break size at which
the local dimension is one. Neither one-sided density exists there.
\end{abstract}


\section{Introduction}
Take a point close to a break of a circle map and record the waiting
times between successive visits to the same small interval. For the
intervals used below, the two possible waiting times are fixed by the
rotation number. Their order carries more information. Among the
points for which the first two waiting times differ, how often does
the shorter one come first?

The answer depends on how the starting point is chosen. Under the
conditional invariant measure the two orders are equally likely at
every level. Under normalized arclength their relative frequencies
determine the size of the break. We first state this distinction
precisely.

Let $T$ be an orientation-preserving homeomorphism of
$\T=\R/\Z$ with irrational rotation number $\rho\in(0,1)$ and marked
point $b$. A lift restricted to the closed interval obtained by
cutting at $b$ is assumed to be $C^2$ with derivative bounded away
from zero. All derivatives at the cut are one-sided. We use the
convention
\begin{equation}\label{eq:break}
 c=\left(\frac{D_-T(b)}{D_+T(b)}\right)^{1/2}\ne1,\qquad
 c_n=c^{(-1)^n}.
\end{equation}
Write $\rho=[0;k_1,k_2,\ldots]$ and let $p_n/q_n$ be its convergents,
starting with $p_0/q_0=0/1$. The arc $I_n$ joins $b$ to
$T^{q_n}b$ in the direction of $q_n\rho-p_n$. Put
\[
 \ell_n=|I_n|,\qquad J_n=I_{n-1}\cup I_n,\qquad
 a_n=\ell_n/\ell_{n-1}.
\]
Here and below $|\,\cdot\,|$ denotes arclength. Endpoints have zero
measure for all the sampling laws used in the paper.

Let $S_n$ denote first return to $J_n$, with return time $\tau_n$.
For $n\ge2$ the long time $q_n$ occurs on $I_{n-1}$ and the short
time $q_{n-1}$ on $I_n$. We write $\PP_n$ for normalized arclength
on $J_n$ and set
\begin{equation}\label{eq:obs}
 \tau_{n,j}(x)=\tau_n(S_n^j x),\qquad
 P_{n,j}=\PP_n\{\tau_{n,j}=q_{n-1}\},\qquad j\ge0 .
\end{equation}
These are successive waiting times along a single orbit. The starting
point is sampled only once. Each probability refers to an ensemble
of such starting points.

\begin{mainthm}[Order of two returns]\label{thm:A}
For every irrational $\rho$,
\begin{equation}\label{eq:ratio}
 \frac{\PP_n\{\tau_{n,0}<\tau_{n,1}\}}
      {\PP_n\{\tau_{n,0}>\tau_{n,1}\}}
 =\frac{P_{n,0}}{P_{n,1}}=c_n+O(\eps_n),
 \qquad \eps_n\longrightarrow0 .
\end{equation}
One may take $\eps_n=h_n+\omega(h_n)$, where $h_n$ is the mesh
of the dynamical partition in \eqref{eq:towers} and $\omega$ is the
modulus of continuity of $D^2T/DT$ on the cut interval.
For $C^{2+\alpha}$ regularity, $0<\alpha<1$, the error is exponentially
small in $n$. With conditional invariant measure in place of $\PP_n$
the ratio is identically one.
\end{mainthm}

Small probabilities need particular care in \eqref{eq:ratio}.
For unbounded partial quotients the two terms may approach zero
together. The estimate will follow from a secant slope on a shrinking
interval whose one endpoint is fixed by the normalization.

For the second result, use the affine coordinate taking
$T^{q_{n-1}}b$ to $-1$ and $b$ to $0$ on $J_n$. Write $f_n$ and $g_n$
for the two return branches on $[-1,0]$ and $[0,a_n]$, respectively.
We compare the second branches on a common domain by evaluating
them at $a_n y$, $0\le y\le1$.

\begin{mainthm}[Three return probabilities]\label{thm:B}
The triple $\mathbf P_n=(P_{n,0},P_{n,1},P_{n,2})$ gives $a_n$ exactly
and determines a pair of increasing fractional-linear maps
$\widehat f_n,\widehat g_n$ by the formulas in
Section~\ref{sec:inverse}. For all sufficiently large $n$,
\begin{equation}\label{eq:recon}
 \|f_n-\widehat f_n\|_{C^2[-1,0]}
 +\|g_n(a_n\,\cdot)-\widehat g_n(a_n\,\cdot)\|_{C^2[0,1]}
 \le C\eps_n.
\end{equation}
No bound on the partial quotients is required. For bounded partial
quotients the reconstruction is uniformly locally Lipschitz at the
observed triples for all large $n$.
\end{mainthm}

The first two results concern individual levels. Our third result
relates measurements at different levels. A \emph{return word} is
the sequence of symbols $L$ and $S$ obtained by replacing the two
waiting times by their long and short labels.

\begin{mainthm}[Periodic tails]\label{thm:C}
Suppose that $T$ is $C^{2+\alpha}$ on the cut interval and that the
continued fraction of $\rho$ is eventually periodic with least tail
period $s$. Put $d=\operatorname{lcm}(s,2)$. Along the residue
classes modulo $d$ the normalized pairs and the triples $\mathbf P_n$
converge exponentially to cycles of least period $d$. Different phases
have different limiting triples. A single limiting triple determines
the oriented break size $c_n$ of that phase and the entire continued
fraction tail starting at that phase.

For some $\gamma>0$ the arclength laws of the first $m$ return
symbols converge to their phase limits in total variation, uniformly
for $1\le m\le \exp(\gamma n)$. The first probabilities over the cycle give the spatial contraction
factor $\Lambda$. Together with the periodic digits they determine
the local dimension $D_b$ of the invariant measure at $b$.
On each side of the break the mass of an adjacent interval of length
$r$, divided by $r^{D_b}$, is asymptotic to a positive, nonconstant
continuous function of $\log r$ with period $\log(1/\Lambda)$.
\end{mainthm}

\subsection*{Background and scope}
Coelho and de Faria \cite{CF} related entrance-time laws for circle
homeomorphisms to continued fraction data. For maps with a break,
Dzhalilov and Karimov \cite{DKentrance} studied entrance times for
the golden mean, and Karimov and Yaxyobekova \cite{KYax} considered
targets from generalized dynamical partitions. Return times and the
continued fraction algorithm are also discussed in \cite{KQJ}.
Our starting point lies in the target. We keep the order of successive
returns and sample with respect to arclength. This last choice matters
because for $C^{2+\alpha}$ maps with one nontrivial break the
invariant probability is singular \cite{DKh}.

The fractional-linear family used below is due to the renormalization
theory of Khanin and Vul \cite{KV}. Khanin and Khmelev \cite{KKh}
studied periodic renormalizations and rigidity. Related work on periodic
points and trajectories of break maps includes \cite{KarAIP}. Khanin and
Koci\'c \cite{KK} proved exponential comparison at a common rotation
number and break size. See also Khanin and Yampolsky \cite{KYa} for
the dynamics of the fractional-linear family, and
\cite{ANA} for approximation under Zygmund-type hypotheses.
For $C^{2+\alpha}$ maps, the approximation estimates in
\cite[\S2.2]{KK} already contain the analytic input for
\eqref{eq:ratio}. We give a direct argument at $C^2$ regularity
and solve the inverse problem using the first three marginals.
Only the periodic part of our argument uses exponential comparison
between different maps.

The invariant measure enters again in Section~\ref{sec:geometry}.
Whereas \cite{DKthermo} studies the distribution of singularity
exponents across a dynamical partition, we fix the marked point
and follow the invariant mass through a full cycle of scales.
The oscillation within one cycle matters. For the period $(1,2)$
it rules out both one-sided derivatives of the invariant distribution
function in the borderline case of local dimension one.

\section{Induction at the break}\label{sec:induction}

\subsection{Closest returns and the two towers}
Our conventions for convergents are
\[
 (p_{-1},q_{-1})=(1,0),\quad (p_0,q_0)=(0,1),\quad
 (p_{n+1},q_{n+1})=k_{n+1}(p_n,q_n)+(p_{n-1},q_{n-1}).
\]
Set $\delta_n=|q_n\rho-p_n|$ and $b_i=T^i b$. We use the identities
\begin{equation}\label{eq:cf}
 q_n\rho-p_n=(-1)^n\delta_n,\quad
 \delta_{n-1}=k_{n+1}\delta_n+\delta_{n+1},\quad
 q_n\delta_{n-1}+q_{n-1}\delta_n=1 .
\end{equation}
The logarithm of the derivative has bounded variation, including
its jump. The Denjoy theorem for this class gives a topological
conjugacy $H$ to the rigid rotation, normalized by $H(b)=0$
\cite{Herman,KV}. The invariant probability $\mu=H^{-1}_*\mathrm{Leb}$
satisfies $\mu(I_n)=\delta_n$.

The two towers over $J_n$ form the dynamical partition
\begin{equation}\label{eq:towers}
 \cP_n=
 \{T^i I_{n-1}:0\le i<q_n\}
 \ \cup\
 \{T^j I_n:0\le j<q_{n-1}\}.
\end{equation}
We use closed intervals to describe geometry and omit endpoints
when recording itineraries. For clarity, one can construct the towers
directly. On the rotation circle the first $k_1$ translates of the
arc $[0,\rho]$ and the remaining arc of length $\delta_1$ give
$\cP_1$. For $k=k_{n+1}$, the identity \eqref{eq:cf} gives
\begin{equation}\label{eq:split}
 I_{n-1}=I_{n+1}\ \cup\
 \bigcup_{i=0}^{k-1} T^{q_{n-1}+i q_n}I_n
 \quad\text{with disjoint interiors}.
\end{equation}
Indeed the successive endpoints advance by $\delta_n$ from the
outer end of $I_{n-1}$ towards $b$ in the rotation coordinate.
Pull back by $H$. Splitting all $q_n$ translates of $I_{n-1}$
adds the translates of $I_n$ with indices $q_{n-1},\ldots,q_{n+1}-1$
to those already present. This proves \eqref{eq:towers} by induction.

The two top images lie in $J_n$ with common endpoint
$b_{q_n+q_{n-1}}$, as is seen by adding the signed displacements
in \eqref{eq:cf}. No lower positive iterate meets the interior of
the base. Thus the actual first return times are $q_n$ on $I_{n-1}$
and $q_{n-1}$ on $I_n$. In particular, the return on $I_n$ lands
in $I_{n-1}$.

The boundary of $\cP_n$ is exactly
$\{b_i:0\le i<q_n+q_{n-1}\}$. This follows by taking both endpoints
of the two towers. If a union of atoms contains $u$ atoms of type
$I_{n-1}$ and $v$ of type $I_n$, its refined counts of types $I_n$
and $I_{n+1}$ are
\begin{equation}\label{eq:count}
 \binom{u'}{v'}=A(k_{n+1})\binom{u}{v},\qquad
 A(k)=\begin{pmatrix} k&1\\1&0\end{pmatrix}.
\end{equation}
For an alternating tail $k,l,k,l,\ldots$, two steps give
$A(l)A(k)=\left(\begin{smallmatrix}lk+1&l\\k&1\end{smallmatrix}\right)$.
This counts each new atom once, including the undivided old atoms.

\subsection{Normalized pairs and their domain}
Let $\chi_n$ be the affine map in the introduction. In a local lift
it is $\chi_n(x)=(-1)^n(x-b)/\ell_{n-1}$. Take the representatives of
the images inside $J_n$ and write
\begin{equation}\label{eq:fg}
 f_n=\chi_n T^{q_n}\chi_n^{-1}\big|_{[-1,0]},\qquad
 g_n=\chi_n T^{q_{n-1}}\chi_n^{-1}\big|_{[0,a_n]} .
\end{equation}
Each branch is extended to its closed domain from the interior.
The values at zero represent different ends of $J_n$. No interior
point visits the break before its return, so the two branches are
$C^2$ up to their endpoints.

Here is the precise pair convention we use, following \cite[\S2]{KK}.
Let $\mathcal X$ consist of pairs of increasing $C^2$
diffeomorphisms onto their images
\[
 f:[-1,0]\to[-b_*,a],\qquad
 g:[0,a]\to[-1,-b_*],\qquad a>0,\quad 0<b_*<1 ,
\]
with $f(0)=a$, $g(0)=-1$ and $f(-1)=g(a)=-b_*$. In particular,
$f(g(0))=g(f(0))$. This endpoint identity is the commutation
condition. We do not require either branch to be defined on the
whole domain of the other. For the pair \eqref{eq:fg} we denote
$b_*$ by $b_n^*$ to distinguish it from an orbit point.

The two branches define a homeomorphism of the circle obtained by
identifying $-1$ with $a$. Its unit coordinate is $(x+1)/(1+a)$.
At the identified endpoints the derivatives need not match.
Section~\ref{sec:glue} gives a smooth choice of coordinate there.
For any pair put
\begin{equation}\label{eq:jump}
 \kappa(f,g)^2=\frac{f'(0)g'(a)}{g'(0)f'(-1)},\qquad \kappa(f,g)>0.
\end{equation}
For \eqref{eq:fg} the two products are one-sided derivatives of
$T^{q_n+q_{n-1}}$ at $b$, in the order fixed by $\chi_n$.
After the initial step the two orbits encounter no break.
All later derivative factors cancel, giving $\kappa(f_n,g_n)=c_n$.

A pair has \emph{strict height} $k$ if $k\ge1$ and
\begin{equation}\label{eq:height}
 -1<f(-1)<\cdots<f^k(-1)=-u<0<f^{k+1}(-1)=v .
\end{equation}
For $k=1$ the first negative image is $-u$. Iteration stops at the
first positive image, so the height counts negative images.
A contact with zero or an orbit remaining negative forever is
excluded. Denote the set of pairs of finite strict height by
$\mathcal D$. Define $L_a(x)=-x/a$ and, on $\mathcal D$, put
\begin{equation}\label{eq:ren}
 \cR(f,g)=
 \left(L_a(f^k\circ g)L_a^{-1}\big|_{[-1,0]},\
 L_a f L_a^{-1}\big|_{[0,u/a]}\right).
\end{equation}
The domain for unlimited iteration is
$\mathcal B=\{P\in\mathcal D:\cR^jP\in\mathcal D\ \text{for all }j\ge0\}$,
with all iterates required to exist. No restriction $a<1$ is imposed.

\begin{proposition}\label{prop:induction}
The map $\cR$ sends $\mathcal D$ into $\mathcal X$, preserves
$\mathcal B$ and replaces $\kappa$ by $\kappa^{-1}$. The pair
$P_n^*=(f_n,g_n)$ of \eqref{eq:fg} belongs to $\mathcal B$, has
height $k_{n+1}$ and satisfies $\cR P_n^*=P_{n+1}^*$.
\end{proposition}
\begin{proof}
Write $x_i=f^i(-1)$ for $0\le i\le k+1$. The intervals
$f^i g([0,a])=[x_i,x_{i+1}]$, $0\le i\le k$, show that all
compositions in \eqref{eq:ren} are defined. The first return to
$[-u,a]$ uses $f$ on $[-u,0)$ and $f^kg$ on $[0,a)$.
On the latter interval the first $k$ images are outside the base,
up to endpoints. The two images are $[v,a]$ and $[-u,v]$ after
closure. Since $0<v<a$, the new pair has values $u/a,-1$ at
zero and common endpoint value $-v/a\in(-1,0)$. Conjugating by
the decreasing affine map $L_a$ preserves the monotonicity of
each branch. This proves closure in $\mathcal X$. The chain rule gives
\[
 \kappa(\cR(f,g))^2=
 \frac{(f^k)'(-1)g'(0)f'(-u)}{f'(0)(f^k)'(f(-1))g'(a)}
 =\frac{f'(-1)g'(0)}{f'(0)g'(a)} .
\]
Invariance of $\mathcal B$ follows from its definition.

For the geometric pair the points $x_i$ up to the crossing are
the coordinates of $b_{q_{n-1}+i q_n}$. In the rotation coordinate
their signed distances in the chosen orientation are
$-\delta_{n-1}+i\delta_n$. Thus $k=k_{n+1}$, $u=\ell_{n+1}/\ell_{n-1}$
and the new base is $J_{n+1}$. The composed return uses
$q_{n-1}+kq_n=q_{n+1}$ original steps. The coordinate change is
$\chi_{n+1}\chi_n^{-1}=L_{a_n}$. Repeating proves the assertion.
\end{proof}

\begin{lemma}\label{lem:rho}
For a pair in $\mathcal B$ of successive heights $h_0,h_1,\ldots$,
the rotation number of its endpoint-identified circle is
\[
 \beta=[0;h_0+1,h_1,h_2,\ldots],\qquad
 \frac{\beta}{1-\beta}=[0;h_0,h_1,h_2,\ldots].
\]
In particular the circle of $P_n^*$ has rotation number
$\delta_n/(\delta_{n-1}+\delta_n)$.
\end{lemma}
\begin{proof}
In the lift using $f$ on the left and $g+1+a$ on the right,
choose an orbit avoiding the endpoints. The number of full turns
is the number of visits to the right
branch up to an error of at most one. Let $\beta'$ be the rotation
number after one induction. In $m$ induced steps let $N_m$ count the
departures from the old right side of the reduced base. Reflection
interchanges the sides, so $N_m/m\to1-\beta'$. These steps take
$m+h_0N_m$ old steps and visit the old right branch $N_m$ times.
It follows that $\beta=(1-\beta')/(1+h_0(1-\beta'))$.
Every subsequent induced rotation number is at most $1/2$ by
the same identity. Substitution gives the continued fractions.
The final equality follows from \eqref{eq:cf}.
\end{proof}

\section{A quantitative estimate on the cut circle}\label{sec:analytic}
Throughout, constants may depend on $T$. We write $u\asymp v$
for positive quantities whose ratio and reciprocal ratio are bounded
uniformly in the level. Write $\cN h=h''/h'$ for the nonlinearity
of an increasing map, and
\[
 h_n=\max_{I\in\cP_n}|I|,\qquad
 \omega(t)=\sup_{|x-y|\le t}|\cN T(x)-\cN T(y)|,\qquad
 \eps_n=h_n+\omega(h_n),
\]
where $x,y$ are in the same closed cut interval. No continuity of
the nonlinearity across the cut is assumed.

\begin{lemma}[Geometry of the towers]\label{lem:bounds}
There is a constant $D>1$ such that
\[
 D^{-1}\le f_n',g_n'\le D,\quad a_n\le D,\quad
 D^{-1}a_n\le 1-b_n^*\le D a_n .
\]
Also $h_n\le C\theta^n$ for some $0<\theta<1$. If the digits are
bounded then $\inf_n a_n>0$.
\end{lemma}
\begin{proof}
The Denjoy inequality gives $D^{-1}\le (T^{q_j})'\le D$
where the derivative exists, with one-sided limits included
\cite[\S2.2]{KK}. To recall why this bound is uniform, apply the
Denjoy--Koksma inequality to $\log DT$ of bounded variation in the
rotation coordinate. The sums differ from $q_j\int\log DT\,d\mu$
by a bounded amount. Integrating the exponential of the sums against
arclength gives $1$ since the iterate has degree one. Hence the
integral of $\log DT$ against $\mu$ is zero. The branch bounds follow
by affine rescaling. Their image lengths are $a_n+b_n^*$ and
$1-b_n^*$, which gives the two length estimates.

Apply the same argument to arcs based at any point $x$, with lengths
$\ell_i(x)$. Only the integrated derivative bounds are needed, so
crossing a break inside such an arc causes no problem. The first
term of the union in \eqref{eq:split} gives
\[
 \ell_{n-1}(x)\ge\ell_{n+1}(x)+D^{-1}\ell_n(x)
 \ge (1+D^{-2})\ell_{n+1}(x).
\]
Taking the supremum proves exponential decay of the mesh. Finally,
if $k_{n+1}\le K$, the lengths in \eqref{eq:split} are bounded above
by $D\ell_n$ and $D^{i+1}\ell_n$, respectively. This gives the
lower bound for $a_n$.
\end{proof}

\subsection{Approximation on a disjoint tower}
For $s>0$ let
\[
 m_s(t)=\frac{t}{s+(1-s)t},\qquad 0\le t\le1 .
\]
These maps fix $0$ and $1$, satisfy $m_s m_t=m_{st}$ under
composition, and have endpoint derivative ratio $s^2$.

\begin{lemma}\label{lem:mob}
Suppose $I,TI,\ldots,T^{q-1}I$ have disjoint interiors, miss the
break in their interiors and have lengths at most $h$. Normalize the
source and target of $T^q|_I$ affinely to $[0,1]$, using the same
orientation on both, and call the resulting map $U$. Then
\[
 \|U-m_s\|_{C^2[0,1]}\le C(h+\omega(h)),\qquad
 s=\sqrt{U'(1)/U'(0)} .
\]
\end{lemma}
\begin{proof}
Normalize each individual step to a map $U_i$ of $[0,1]$ and put
$t_i=|T^i I|$. With a common choice of orientation,
$\cN U_i$ is a signed multiple of $\cN T$ with factor of magnitude
$t_i$. Hence $\|\cN U_i\|_\infty\le Ct_i$ and its oscillation is at
most $t_i\omega(h)$. Put $s_i=\exp(\frac12\int_0^1\cN U_i)$.
The function
$\cN m_{s_i}(x)=2(s_i-1)/(s_i+(1-s_i)x)$
has the same integral and oscillation at most $Ct_i^2$.
It follows that
\[
 \|\cN U_i-\cN m_{s_i}\|_\infty
 \le t_i\omega(h)+Ct_i^2.
\]
For an endpoint-fixing diffeomorphism $V$ the derivative is
$\exp(\int_0^x\cN V)$ divided by its integral over $[0,1]$.
This formula and $V''=V'\cN V$ give the same bound, up to a
constant, for $\|U_i-m_{s_i}\|_{C^2}$.

The sums $\sum t_i\le1$ and $\sum|\log s_i|\le C$ bound all partial
products of the $m_{s_i}$ in $C^3$. Partial compositions of the
$U_i$ are uniformly bounded in $C^2$ since
$|\log U_i'|\le Ct_i$ and
$\cN(VW)=(\cN V\circ W)W'+\cN W$ for composition.
Replace the outermost factor first and proceed inwards.
At each replacement the outer composition has a uniform $C^3$
bound and the inner one a uniform $C^2$ bound. The chain rule and
the mean value theorem bound the total error by
$C\sum_i(t_i\omega(h)+t_i^2)$. The product of the $s_i$ is $s$,
as each factor fixes both endpoints.
\end{proof}

\subsection{How the two branches determine one coefficient}
For a fixed level abbreviate
\[
 f=f_n,\quad g=g_n,\quad a=a_n,\quad B=b_n^*,\quad
 C_0=c_n,\quad M=\sqrt{f'(0)/f'(-1)},\quad d_0=a+BM .
\]
All these symbols in the present subsection refer to this one level.
By \eqref{eq:jump}, $\sqrt{g'(a)/g'(0)}=C_0/M$.
Applying Lemma~\ref{lem:mob} to each tower gives the approximants
\begin{equation}\label{eq:proj0}
 F(x)=\frac{a+d_0x}{1-(M-1)x},\qquad
 G(x)=\frac{-1+(1-BM/C_0)x/a}{1+(M/C_0-1)x/a}.
\end{equation}
Indeed, $F(x)=-B+(a+B)m_M(1+x)$ and
$G(x)=-1+(1-B)m_{C_0/M}(x/a)$. Thus
\begin{equation}\label{eq:projbound}
 \|f-F\|_{C^2[-1,0]}\le C\eps_n,\qquad
 \|g(a\,\cdot)-G(a\,\cdot)\|_{C^2[0,1]}\le Ca\eps_n .
\end{equation}
The factor $a$ in the second estimate comes from the image length
$1-B\asymp a$.

\begin{lemma}[Compatibility at the break]\label{lem:defect}
One has $|d_0-C_0|\le C\eps_n$.
\end{lemma}
\begin{proof}
Consider the one-sided germs $g\circ f$ at $0^-$ and $f\circ g$ at
$0^+$. They represent the same iterate $T^{q_n+q_{n-1}}$ on opposite
sides of the initial break, with the same affine choice of scale.
Writing this iterate as $U\circ T$, the outer map $U$ is $C^2$
near $T(b)$, since the break orbit is not periodic.
In the difference of nonlinearities the terms containing $\cN U$
cancel, by \eqref{eq:break}. More explicitly, if $\sigma$ and $\tau$
are the original sides corresponding to $0^-$ and $0^+$, then
$D_\sigma T(b)=C_0^2 D_\tau T(b)$ and
\begin{equation}\label{eq:germ}
 \cN(g\circ f)(0^-)-C_0^2\cN(f\circ g)(0^+)
 =(-1)^n\ell_{n-1}
 \big(\cN_\sigma T(b)-C_0^2\cN_\tau T(b)\big).
\end{equation}
Only one-sided values from within each branch are used.

In \eqref{eq:germ} we may replace $f,g$ by $F,G$ with error
$O(\eps_n/a)$. In fact the endpoints match exactly. By
\eqref{eq:projbound}, the error in $g'$ is $O(\eps_n)$ and that in
$g''$ is $O(\eps_n/a)$. The first derivatives stay bounded away
from zero and $\|\cN G\|_\infty=O(1/a)$. The chain rule gives the
asserted error on both sides.

For the fractional-linear pair the difference is explicit. Write
$v=M-1$, $w=(M/C_0-1)/a$, $e=(1-BM/C_0)/a$. The denominators of
$G\circ F$ and $F\circ G$, after clearing internal fractions, are
\[
 1+wa+(wd_0-v)x,\qquad M+(w-ve)x .
\]
A fractional-linear map with denominator $A+Dx$ has nonlinearity
$-2D/A$ at zero. Substituting $BM=d_0-a$ gives
\begin{equation}\label{eq:algebra}
 \cN(G\circ F)(0)-C_0^2\cN(F\circ G)(0)
 =\frac{2(C_0-1)(d_0-C_0)}{a}.
\end{equation}
Multiply by $a$ and use $a\ell_{n-1}=\ell_n\le h_n$.
Both possible values of $C_0$ are separated from $1$ for the
fixed map under consideration.
\end{proof}

For later use introduce the standard family \cite{KV,KK,KYa}
\begin{equation}\label{eq:canonical}
 \begin{split}
 F_{a,M,C_0}(x)&=\frac{a+C_0x}{1-(M-1)x},\qquad -1\le x\le0,\\
 G_{a,M,C_0}(x)&=\frac{x-C_0}{C_0+(M-C_0)x/a},\qquad 0\le x\le a.
 \end{split}
\end{equation}
In the norm in \eqref{eq:recon} the true pair is within
$O(\eps_n)$ of \eqref{eq:canonical}. This follows from
\eqref{eq:projbound} and Lemma~\ref{lem:defect} by replacing
$d_0$ by $C_0$ and $BM$ by $C_0-a$ in \eqref{eq:proj0}.
In the second branch this estimate is in the coordinate $x=ay$.
For $C^{2+\alpha}$ maps the stronger parameter estimates of
\cite[\S2.2]{KK} are available. Our use of \eqref{eq:algebra}
requires only a modulus of continuity on the cut interval.

\section{Recovering the jump and the branches}\label{sec:inverse}
Work in the normalized interval $[-1,a]$ and suppress $n$ in the
probabilities, writing $P_j=P_{n,j}$. Let $E_j$ be the set of
points whose $(j+1)$st waiting time is short. If $-r=f^{-1}(0)$,
then
\begin{equation}\label{eq:firsttwo}
 E_0=[0,a),\quad E_1=[-r,0),\qquad
 a=\frac{P_0}{1-P_0},\quad r=\frac{P_1}{1-P_0}.
\end{equation}
In particular $E_0$ and $E_1$ are disjoint and $a/r\in[D^{-1},D]$
by the mean value theorem.

\begin{proof}[Proof of Theorem~\ref{thm:A}]
Set
\begin{equation}\label{eq:error}
 E(x)=(1-(M-1)x)f(x)-a-d_0x .
\end{equation}
By \eqref{eq:projbound}, $E(0)=0$ and $\|E\|_{C^2}\le C\eps_n$.
Evaluating at $-r$ gives
\[
 \widehat c_n:=\frac{P_0}{P_1}=\frac a r
 =d_0-\frac{E(-r)}{r}=c_n+O(\eps_n).
\]
The last step uses the bound on $E'$ and Lemma~\ref{lem:defect}.
In particular no lower bound for $r$ is needed. The events $SL$ and
$LS$ are exactly $E_0$ and $E_1$, up to endpoints. Under the invariant
probability conditioned on $J_n$, the first return preserves the
conditional measure. The two events then have the same probability,
namely $\delta_n/(\delta_{n-1}+\delta_n)$. Exponential decay in
the H\"older case follows from Lemma~\ref{lem:bounds}.
\end{proof}

The same ratio has a geometric interpretation. The point $-r$ in
the normalized coordinate is $T^{-q_n}b$ in the original circle.
Thus, writing $I_n^-$ for the arc from $b$ to $T^{-q_n}b$ in the
direction opposite to $I_n$, we obtain the exact identity
\[
 \frac{\PP_n(SL)}{\PP_n(LS)}=\frac{|I_n|}{|I_n^-|}.
\]
It allows a direct check of the statistic by forward and backward
iteration of the break. A bounded version of the statistic is
\begin{equation}\label{eq:asymmetry}
 (-1)^n\frac{\PP_n(SL)-\PP_n(LS)}
               {\PP_n(SL)+\PP_n(LS)}
 =\frac{c-1}{c+1}+O(\eps_n).
\end{equation}
A continuous initial density $w$ with $w(b)>0$ gives the same limit.
Indeed its mean on any subinterval of $J_n$ differs from $w(b)$ by
at most the oscillation of $w$ on $J_n$. After conditioning, the
relative change in the ratio is of that order, even if $|E_1|$
is very small in the normalized coordinate.

\subsection{The third observation}
\begin{figure}[htb]
\centering
\begin{tikzpicture}[x=5.75cm,y=0.58cm,font=\small]
\definecolor{ink}{RGB}{25,68,89}
\definecolor{track}{RGB}{228,234,237}
\newcommand{\tracks}{
\foreach \j in {0,1,2}{
 \fill[track] (0,-\j-.19) rectangle (1,-\j+.19);
 \node[anchor=east] at (-.018,-\j) {$E_{\j}$};}
\draw[thin] (0,-2.52)--(1,-2.52);
\node[below] at (0,-2.53) {$-1$};
\node[below] at (1,-2.53) {$a$};}
\begin{scope}
\tracks
\node at (.5,.79) {Even phase, $k=1$};
\fill[ink] (.46351565,-.19) rectangle (1,.19);
\fill[ink] (.10585942,-1.19) rectangle (.46351565,-.81);
\fill[ink] (0,-2.19) rectangle (.10585942,-1.81);
\fill[ink] (.63342767,-2.19) rectangle (1,-1.81);
\foreach \x/\lab in {.46351565/0,.10585942/-r,.63342767/z}{
 \draw[densely dotted,black!65] (\x,.31)--(\x,-2.52);
 \node[below] at (\x,-2.53) {$\lab$};}
\end{scope}
\begin{scope}[xshift=74mm]
\tracks
\node at (.5,.79) {Odd phase, $k=2$};
\fill[ink] (.82566664,-.19) rectangle (1,.19);
\fill[ink] (.56416659,-1.19) rectangle (.82566664,-.81);
\fill[ink] (.24571920,-2.19) rectangle (.56416659,-1.81);
\foreach \x/\lab in {.82566664/0,.56416659/-r,.24571920/-W}{
 \draw[densely dotted,black!65] (\x,.31)--(\x,-2.52);
 \node[below] at (\x,-2.53) {$\lab$};}
\end{scope}
\end{tikzpicture}
\caption{Starting points giving a short wait at positions $0,1,2$
in the two limit pairs of Table~\ref{tab:phases}. The dark lengths
as fractions of a row are $P_0,P_1,P_2$. On the left, the two dark
pieces of $E_2$ meet at the identified endpoints. The diagram was
drawn in TikZ from computed endpoints with AI assistance.}
\label{fig:arcs}
\end{figure}
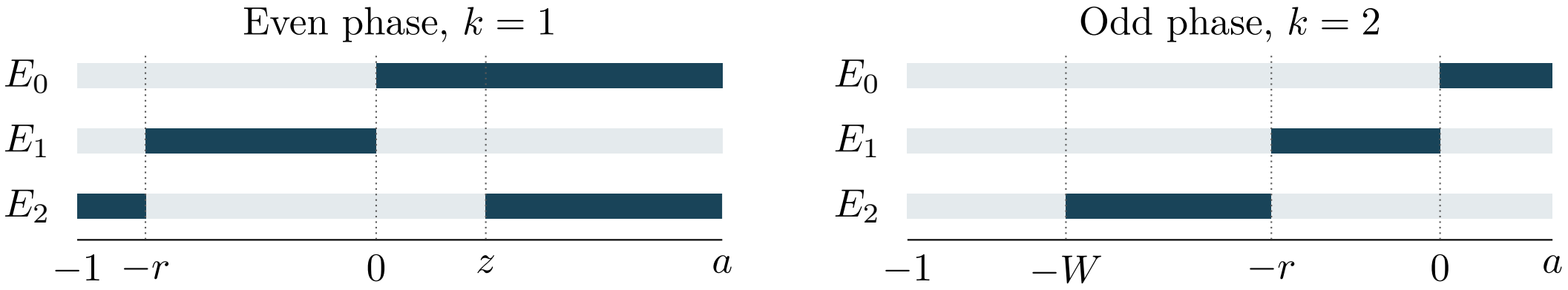

There are two ways in which the inverse image of $E_1$ can meet the
seam. Set
\begin{equation}\label{eq:W}
 W=\frac{P_1+P_2}{1-P_0}=r+(1+a)P_2,\qquad \widehat C=\frac a r .
\end{equation}
If $k_{n+1}\ge2$, then $f(-1)<-r$, so that
$E_2=[-W,-r)$ and $f(-W)=-r$, with $r<W<1$.
If $k_{n+1}=1$, then $-r<f(-1)<0$ and
\[
 E_2=[-1,-r)\cup[z,a),\qquad g(z)=-r,\qquad z=1+a-W\in(0,a).
\]
In this case $W>1$. Equality $W=1$ would mean $f^2(-1)=0$,
which is excluded. The probabilities alone therefore select the
appropriate line of the formula
\begin{equation}\label{eq:recoverM}
 M^\circ=
 \begin{cases}
 1+\dfrac{\widehat C W-a-r}{rW},& W<1,\\[6pt]
 \dfrac{\widehat C^2(1-r)}{1+a-W},& W>1 .
 \end{cases}
\end{equation}
Use $\widehat M=M^\circ$ if $M^\circ>\widehat C-a$ and set
$\widehat M=\widehat C$ otherwise. Our reconstructed pair is
\begin{equation}\label{eq:recoveredpair}
 (\widehat f_n,\widehat g_n)=
 (F_{a,\widehat M,\widehat C},G_{a,\widehat M,\widehat C}).
\end{equation}
The last choice in the rule for $\widehat M$ ensures a positive
length for the image of the second branch. Figure~\ref{fig:arcs}
illustrates the two forms of $E_2$.

\begin{proof}[Proof of Theorem~\ref{thm:B}]
We prove $M^\circ-M=O(\eps_n)$ without an arithmetic restriction.
For $W<1$ the equalities $f(-r)=0$ and $f(-W)=-r$ give
\[
 rW(M^\circ-M)=E(-W)-\frac{W}{r}E(-r).
\]
The function $E(-t)/t=-\int_0^1 E'(-st)\,ds$ has Lipschitz
constant at most $\|E''\|_\infty/2$. The numerator is therefore
$O(\eps_n W(W-r))$. Since $W-r\le Dr$, this proves the claim.
The cancellation in this divided difference is important when the
short arc occupies only a small fraction of the target.

For $W>1$ we have $1-r\le Dz$, $z\le a$ and $r\le Da$.
Consequently $a\ge1/(2D)$, and $r\ge a/D$ is bounded below.
By \eqref{eq:canonical}, the functions $g$ and $G_{a,M,C_0}$ agree
at zero and their derivatives differ by $O(\eps_n)$ on $[0,a]$.
Substitution of $g(z)=-r$ gives
\[
 C_0(1-r)-z-r(M-C_0)z/a=O(\eps_n z).
\]
Replacing $C_0$ by $\widehat C$ costs only $O(\eps_n z)$ since
$1-r\le Dz$. Now $r\widehat C=a$ yields
$M=\widehat C^2(1-r)/z+O(\eps_n)$.

If the correction in \eqref{eq:recoveredpair} is needed, then
\[
 0<M(1-B)=M-(d_0-a)
 \le |M-M^\circ|+|\widehat C-d_0|=O(\eps_n).
\]
Thus $a=O(\eps_n)$ and $|M-\widehat C|=O(\eps_n)$ as well.
In both cases $0<(\widehat C-a)/\widehat M<1$, since $r<1$.
The maps in \eqref{eq:recoveredpair} are increasing with the required
endpoint values. In coordinates $x$ and $y=x/a$ their denominators
are bounded away from zero, and the maps depend smoothly on the
three parameters with uniform bounds on the relevant compact set.
Together with \eqref{eq:canonical} this proves \eqref{eq:recon}.

If $k_i\le K$, let $a_j\ge\eta>0$ for all $j$. Then
$b_j^*\ge a_ja_{j+1}\ge\eta^2$ by \eqref{eq:height}.
When $W<1$, the difference $(-r)-f(-1)$ is bounded below
by $D^{-1}a_na_{n+1}$, since $f^2(-1)\le-a_na_{n+1}$.
Hence $1-W\ge D^{-2}a_na_{n+1}$. When $W>1$,
$1-r\ge B/D$ and $z\ge(1-r)/D$. Also
$W-1=a-z\ge(f(-1)+r)/D$ and
$f(-1)+r\ge f^2(-1)/D=a_n b_{n+1}^*/D$.
Thus the formulas stay on separated compact subsets of their two
domains. The correction is eventually inactive, and the claimed
Lipschitz bound follows by differentiation.
\end{proof}

\begin{remark}[Information in two observations]\label{rem:two}
In the family \eqref{eq:canonical}, fix $0<a<C_0$ and let
$M>C_0-a$ vary. The first two probabilities are always
$a/(1+a)$ and $a/(C_0(1+a))$, since the zero of $F$ is $-a/C_0$.
The endpoint $F(-1)=(a-C_0)/M$ varies. Thus the first two
marginals alone do not specify an arbitrary pair in this family.
The third marginal resolves this ambiguity away from the contact
$F^2(-1)=0$. This observation concerns a single pair, without a
prescribed infinite sequence of heights.
\end{remark}

\subsection{Sampling error}
The probabilities in \eqref{eq:obs} can be estimated by independent
starts. For each of $N$ points sampled under $\PP_n$ record three
successive times and let $\overline{\mathbf P}_n$ denote the three
empirical proportions. The times within one observation need not be
independent. For any $u>0$, Hoeffding's inequality \cite{Hoeffding}
and a union bound give
\[
 \Pr\{\|\overline{\mathbf P}_n-\mathbf P_n\|_\infty>u\}
 \le 6\exp(-2Nu^2).
\]
For bounded type and all large $n$, there are $u_0,C>0$ independent
of $n,N$ such that for $0<u<u_0$ the error in the branch functions
on the fixed domains, including the error in $a_n$, is at most
$C(\eps_n+u)$ outside this exceptional event. Here each second
branch is pulled back to $[0,1]$ with its own estimated or true
endpoint. This follows from the last part of Theorem~\ref{thm:B}.
Counting overlapping transitions on a single long orbit would
lose the signal in \eqref{eq:asymmetry}. In any binary word the
counts of $SL$ and $LS$ differ by at most one.

\section{Periodic continued fractions and return words}\label{sec:periodic}
In this section assume $C^{2+\alpha}$ regularity on the cut interval,
$0<\alpha<1$. We use the comparison theorem of Khanin and
Koci\'c \cite[Theorem~1.1]{KK}. For two such maps with the same
irrational rotation number and the same break size, the first
normalized branches based at their breaks satisfy
\begin{equation}\label{eq:KK}
 \|f_i^{(1)}-f_i^{(2)}\|_{C^2[-1,0]}\le C\lambda^i,\qquad 0<\lambda<1.
\end{equation}
Equality of rotation numbers alone is insufficient here. To use
\eqref{eq:KK} at two depths of the same induction we must first
make sure that each induced pair represents a map with only one
break.

\subsection{Removing the extra seam}\label{sec:glue}
\begin{lemma}\label{lem:glue}
Let $P=(f,g)\in\mathcal B$ have $C^{2+\alpha}$ branches and
$\kappa(P)\ne1$. The endpoint-identified circle admits a coordinate
in which its map has only one break, of size $\kappa(P)$, and is
$C^{2+\alpha}$ on the cut circle. This coordinate can be chosen
affine near $0$. In this coordinate the normalized pairs of the
circle map agree with $\cR^i P$ for all sufficiently large $i$.
\end{lemma}
\begin{proof}
Choose a positive $C^{1+\alpha}$ function $w$ on $[-1,a]$ equal
to $f'$ near $-1$, to $g'$ near $a$, and constant near $0$.
A partition of unity gives such a function. Let
$\Phi(x)=(\int_{-1}^x w(t)\,dt)/(\int_{-1}^a w(t)\,dt)$. Near the seam, using a lift through
zero for the new unit coordinate, the old map as a function of
$\Phi(x)$ is affine on both sides with the same slope and value.
Indeed the two expressions are obtained by integrating $f'$ from
$-1$ and $g'$ from $a$, with common initial value $f(-1)=g(a)$.
Postcomposition by $\Phi$ is smooth there to the required order.
At the mark the derivative ratio of the new map is
\[
 \frac{\Phi'(a)f'(0)}{\Phi'(-1)g'(0)}
 =\frac{g'(a)f'(0)}{f'(-1)g'(0)} .
\]
All other points are regular.

By Lemma~\ref{lem:rho}, the first digit for the glued map is $k+1$,
where $k$ is the height of $P$. Starting at $0$, its first image is
the seam, and its $(k+1)$st image is $f^k(-1)=-u$. Its first
two closest-return arcs in the old coordinate are therefore
$[0,a]$ and $[-u,0]$. Their induced branches are exactly the ones
in the proof of Proposition~\ref{prop:induction}. The subsequent
digits are the subsequent heights. By induction the successive
return arcs are obtained by repeating the same cuts. They shrink to
the mark by Lemma~\ref{lem:bounds} for the glued map. Once the
entire base is in the affine part of $\Phi$, normalizing the source
and target cancels this affine change exactly.
\end{proof}

\subsection{The phase limits}
Choose $N\ge2$ so that the digits starting at $k_{N+1}$ have least
period $s$, and set $d=\operatorname{lcm}(2,s)$. For pairs $P,Q$
with right endpoints $a,\widetilde a$ let
\[
 \mathrm{dist}_2(P,Q)=
 \|f-\widetilde f\|_{C^2[-1,0]}+
 \|g(a\,\cdot)-\widetilde g(\widetilde a\,\cdot)\|_{C^2[0,1]}.
\]
The first term controls $|a-\widetilde a|$.

\begin{proposition}\label{prop:phases}
There are fractional-linear pairs $Z_j$, $0\le j<d$, with
$\cR Z_j=Z_{j+1\bmod d}$, and constants $C>0$, $0<\xi<1$, such that
\[
 \mathrm{dist}_2(P_n^*,Z_j)\le C\xi^n
 \qquad\text{for }n=N+j+md,\quad m\ge0 .
\]
The pair $Z_j$ depends only on $c_{N+j}$ and the digit sequence
beginning at $k_{N+j+1}$. All $d$ limiting triples are distinct.
\end{proposition}
\begin{proof}
Glue $P_N^*$ and $P_{N+d}^*$ using Lemma~\ref{lem:glue}. Their
rotation numbers agree by Lemma~\ref{lem:rho}, and their break sizes
agree because $d$ is even. Applying \eqref{eq:KK} and discarding a
finite initial segment gives
$\|f_{n+d}-f_n\|_{C^2}\le C\lambda^{n-N}$.
Summation along each phase gives exponential convergence of $f_n$.
It also gives convergence of $a_n=f_n(0)$ and
$M_n=\sqrt{f_n'(0)/f_n'(-1)}$. Equation~\eqref{eq:canonical}
and the estimates following it now give the claimed convergence
of both branches, possibly with a larger $\xi<1$.

The digits are bounded. Thus $a_n$ is bounded away from zero, and
so are $b_n^*$ and $1-b_n^*$ by Lemma~\ref{lem:bounds} and
$b_n^*\ge a_na_{n+1}$. At a crossing of height $k_{n+1}$ the two
distances from zero are $a_na_{n+1}$ and $a_n b_{n+1}^*$, also
bounded below. Hence the height is preserved in the limit and
\eqref{eq:ren} passes to the limit at every phase. In particular
all the $Z_j$ belong to $\mathcal B$. Applying the same gluing and
comparison argument to two starting pairs with matching tails and
oriented break sizes proves independence of the initial map.

The inverse images defining $E_0,E_1,E_2$ converge exponentially,
by the uniform lower derivative bounds and the strict crossing
inequalities. Thus the triples have phase limits. At a limiting
triple the formulas of Section~\ref{sec:inverse} recover the pair
exactly. If two triples agree, the oriented break sizes agree and
so do all future heights. The first equality requires an even
phase difference because $c\ne1$, and the second requires a
multiple of $s$. Their difference must be a multiple of $d$.
\end{proof}

The proof gives an inverse interpretation of the phase limit.
One obtains the oriented size from the ratio of the first two
coordinates, computes the pair from the third, and reads the
successive digits from \eqref{eq:height} and \eqref{eq:ren}.
This is a statement about exact limiting data. At finite precision
one can guarantee only a finite prefix without further error control.

\subsection{Observation windows of increasing length}
Let $\mathcal L_{n,m}$ be the law of the first $m$ symbols under
$\PP_n$. Define $\mathcal L^{(j)}_m$ similarly for the endpoint-identified
pair $Z_j$, using uniform length in its interval coordinate.
The smoothing of the seam in Lemma~\ref{lem:glue} is used only
to compare maps. We do not use its coordinate for sampling.

\begin{proposition}\label{prop:words}
For some $C,B_0>0$ and $0<\xi<1$, for all $m\ge1$ and
$n\equiv N+j\pmod d$, $n\ge N$,
\begin{equation}\label{eq:wordbound}
 \|\mathcal L_{n,m}-\mathcal L^{(j)}_m\|_{\TV}
 \le C m^{B_0+2}\xi^n .
\end{equation}
Here total variation is the supremum over events in $\{L,S\}^m$.
\end{proposition}
\begin{proof}
Use the affine unit coordinate $(x+1)/(1+a)$ for both pairs.
Let $U_n$ and $V_j$ denote their circle maps in that coordinate.
Their cuts are $\zeta_n=1/(1+a_n)$ and $\zeta^{(j)}=1/(1+Z_{j,f}(0))$,
where $Z_{j,f}$ denotes the first branch. Proposition~\ref{prop:phases}
gives
\[
 |\zeta_n-\zeta^{(j)}|+\sup_x d_{\T}(U_n x,V_j x)\le C\xi^n .
\]
For points between the two cuts use that both cuts map to the seam
and that the branch derivatives are bounded above. The same bound
holds for the inverses by the lower derivative bounds.

For the finitely many limit maps we claim
$\operatorname{Lip}(V_j^{-h})\le C(1+h)^{B_0}$ for $h\ge0$.
Their rotation numbers have bounded digits by Lemma~\ref{lem:rho}.
For each convergent denominator $Q$ the derivatives of $V_j^{\pm Q}$
are uniformly bounded. Indeed the Denjoy argument of
Lemma~\ref{lem:bounds} applies to the two-piece map as well,
since $\log DV_j$ has bounded variation and the map is conjugate
to an irrational rotation by Lemma~\ref{lem:glue} and Denjoy's theorem.
Greedily subtracting the largest denominator no greater than the
remainder expresses $h$ as a sum of $O(\log(2+h))$ denominators.
Each occurs a bounded number of times, and the denominators grow
at least as fast as Fibonacci numbers. Multiplying the Lipschitz
bounds proves the claim.

Replace the factors of $U_n^{-h}$ one at a time, starting from
the outside. Applying the preceding bound to each outer power
of $V_j^{-1}$ yields
\[
 \sup_x d_{\T}(U_n^{-h}x,V_j^{-h}x)
 \le C(1+h)^{B_0+1}\xi^n .
\]
Couple the words using the same uniform point in the unit interval.
At position $h$ the short-symbol arc has endpoints
$U_n^{-h}\zeta_n$ and $U_n^{-h}0$, with corresponding endpoints
for $V_j$. For the length of its symmetric difference with the
limit arc one must also control winding at the seam. Choose
degree-one lifts of the inverses that are uniformly $O(\xi^n)$
apart. The same telescoping estimate holds on $\R$ for these lifts,
and we apply it to the two endpoints of $[\zeta_n,1]$ and
$[\zeta^{(j)},1]$. Projection can only reduce the length bound
from the two lifted intervals. The probability of unequal symbols
at position $h$ is therefore at most $C(1+h)^{B_0+1}\xi^n$.
Summing over $0\le h<m$ gives \eqref{eq:wordbound}.
\end{proof}

Any $0<\gamma<-\log(\xi)/(B_0+2)$ gives the observation windows
in Theorem~\ref{thm:C}. For the actual waiting times one also has
an elementary conversion from symbols to units of $q_n$. At
phase $j$, the value assigned to $L$ is $1$ and that assigned to
$S$ is
\[
 q_{n-1}/q_n=[0;k_n,k_{n-1},\ldots,k_1].
\]
This converges exponentially to the backward periodic continued
fraction at that phase, since the common prefix grows linearly in
$n$. The total-variation statement concerns the symbols. Replacing
a moving atom by its limiting position in the real-valued law
generally gives weak convergence only.

\section{Spatial scaling at the break}\label{sec:geometry}
Keep the assumptions and the indexing of Section~\ref{sec:periodic}.
Write $P^{(j)}_0$ for the limiting short-return probability at
phase $j$ and let
\begin{equation}\label{eq:L}
 A_j^*=\frac{P^{(j)}_0}{1-P^{(j)}_0},\qquad
 \Lambda=\prod_{j=0}^{d-1}A_j^*,\qquad
 \lambda_*=\operatorname{spr}\big(A(k_{N+d})\cdots A(k_{N+1})\big),
\end{equation}
where $\operatorname{spr}$ denotes spectral radius and $A(k)$ is
defined in \eqref{eq:count}. The factors in $\Lambda$ need not be
smaller than one individually.

\begin{proposition}\label{prop:dimension}
One has $0<\Lambda<1<\lambda_*$. For each phase there are positive
constants $C_j,D_j$ and $0<\nu<1$ such that, for $n=N+j+md$,
\begin{equation}\label{eq:scaling}
 \ell_{n-1}=C_j\Lambda^m(1+O(\nu^m)),\qquad
 q_n=D_j\lambda_*^m(1+O(\nu^m)).
\end{equation}
In particular
\begin{equation}\label{eq:dimension}
 \mu(B(b,r))\asymp r^{D_b}\quad (r\downarrow0),\qquad
 D_b=\lim_{r\downarrow0}\frac{\log\mu(B(b,r))}{\log r}
     =\frac{\log\lambda_*}{\log(1/\Lambda)} .
\end{equation}
\end{proposition}
\begin{proof}
By \eqref{eq:firsttwo} and Proposition~\ref{prop:phases},
$a_n=A_j^*+O(\xi^n)$ at phase $j$. Multiplying $d$ consecutive
ratios gives
$\ell_{n+d-1}/\ell_{n-1}=\Lambda(1+O(\xi^n))$.
The two-level contraction in Lemma~\ref{lem:bounds} shows that the
limit is strictly below one. Summing the logarithms of the relative
errors over the successive periods gives a convergent series with
an exponentially small tail. This proves the first formula.

The period matrix is positive with determinant one since $d$ is
even. Its eigenvalues are $\lambda_*>1$ and $\lambda_*^{-1}$,
and cyclic permutations have the same eigenvalues. Applying its
powers to the positive vector $(q_n,q_{n-1})^{\mathsf t}$ at the
start of a phase proves the second formula. Also
$\delta_{n-1}\asymp 1/q_n$ by \eqref{eq:cf}. Hence
$\mu(J_n)\asymp |J_n|^{D_b}$. Each $J_n$ contains a centered ball
of radius comparable to $|J_n|$ by bounded geometry.
For any sufficiently small $r$ take $n$ with
$|J_{n+1}|<r\le|J_n|$. The adjacent lengths are comparable.
Then $J_{n+1}\subset B(b,r)$, and the ball is contained in
$J_{n-h}$ for a fixed $h$, by the uniform two-level contraction
and the centered ball bound. This proves \eqref{eq:dimension}.
\end{proof}

The corresponding scaling for the return branches is as follows. Write $Z_{j,f},Z_{j,g}$ for the branches at a phase limit.
For $n=N+j+md$ we have
\[
 \begin{aligned}
 \chi_n T^{q_n}\chi_n^{-1}(x)
     &= Z_{j,f}(x)+O(\xi^n), && -1\le x\le0,\\
 \chi_n T^{q_{n-1}}\chi_n^{-1}(a_n y)
     &= Z_{j,g}(A_j^* y)+O(\xi^n), &&0\le y\le1 .
 \end{aligned}
\]
The errors hold in $C^2$ on the displayed domains. In the periodic
pair itself the corresponding identities have zero error. The signed
spatial change across the $d$ inductions is $1/\Lambda$, since
each change is $-1/A_j^*$ and $d$ is even.

\subsection{Oscillations within a cycle}\label{sec:profile}
Let $m_+(r)=\mu([b,b+r])$ and $m_-(r)=\mu([b-r,b])$ for small
$r>0$, using a local lift. The estimate \eqref{eq:dimension} leaves
open whether either mass is asymptotic to a constant times $r^{D_b}$.
The return maps resolve this question.

\begin{theorem}\label{thm:profiles}
There are $\eta>0$ and positive, nonconstant, continuous functions
$L_+$ and $L_-$ of period $\log(1/\Lambda)$ such that
\begin{equation}\label{eq:profiles}
 m_\pm(r)=r^{D_b}\big(L_\pm(\log r)+O(r^\eta)\big)
 \qquad (r\downarrow0).
\end{equation}
In particular, if $D_b=1$, each one-sided difference quotient of
the invariant distribution function has a nondegenerate closed
interval of limit values contained in $(0,\infty)$.
\end{theorem}
\begin{proof}
We first compare invariant probabilities in the affine unit coordinate
of Proposition~\ref{prop:words}. Choose $N$ even and fix the phase
$n=N+md$. Let $U_n,V$ be the maps of $P_n^*,Z_0$ and let
$\sigma_n,\sigma$ be their invariant probabilities. The first is
the conditional measure of $\mu$ on $J_n$ in this coordinate.
Both maps have the same bounded-type rotation number $\beta$.
We claim that for some $0<\theta<1$,
\begin{equation}\label{eq:weak}
 \sup_{I\text{ an arc}}|\sigma_n(I)-\sigma(I)|=O(\theta^n).
\end{equation}

Let $K$ be the increasing conjugacy of $V$ to rotation by $\beta$,
so $K_*\sigma$ is uniform. It is H\"older continuous. Indeed the
tower bounds of Lemma~\ref{lem:bounds} apply after smoothing the seam
of $V$, a bi-Lipschitz change of coordinates. The lower bound on
successive length ratios gives a lower bound $C_1\zeta^i$,
$0<\zeta<1$, on the length of every level-$i$ atom. To see this for
translates, use the same splitting argument at an arbitrary base
point, with the same derivative bounds. The initial arc lengths have
positive minima by compactness. Each atom has mass at most $C_2\tau^i$
for some $\tau<1$, by the continued fraction identities. An arc
shorter than $C_1\zeta^i$ meets at most two such atoms in their
interiors. Taking the largest applicable $i$ proves the assertion.

By Proposition~\ref{prop:phases} and this H\"older bound,
$K U_n K^{-1}$ is within $\Delta_n=O(\xi_1^n)$ of rotation by
$\beta$ for some $\xi_1<1$. Its first $Q$ iterates shadow the
corresponding rotation iterates to within $Q\Delta_n$, since rotations
are isometries. For a convergent denominator $Q$ of $\beta$, the
fraction of visits of the rotation to any arc differs from its
length by at most $2/Q$, by Denjoy--Koksma. Enlarge and shrink the
arc by $Q\Delta_n$ at each end and integrate the resulting bounds
against $K_*\sigma_n$. Invariance bounds the discrepancy of this
measure from uniform length by $2/Q+2Q\Delta_n$. As the digits are
bounded, we can take $Q\asymp\xi_1^{-n/2}$. Pulling the arcs back
gives \eqref{eq:weak}.

Write $s_m=\ell_{n-1}$, $e_m=\delta_{n-1}$ and
$\alpha_0=\delta_n/\delta_{n-1}$, which is constant along the phase.
Then $e_m=e_0\lambda_*^{-m}$ exactly. Indeed
$(\delta_{n-1},\delta_n)^{\mathsf t}$ is the transpose of the
period matrix in \eqref{eq:L} applied to
$(\delta_{n+d-1},\delta_{n+d})^{\mathsf t}$. The vectors are positive
and proportional. Also $s_m=s_*\Lambda^m(1+O(\nu^m))$ for a constant $s_*>0$ by
\eqref{eq:scaling}. Fix $0<x_0<\min(1,\inf_n a_n)$ and set
\[
 B_{\pm,m}(x)=m_\pm(s_m x)/e_m,\qquad 0\le x\le x_0 .
\]
In the unit coordinate these functions are $1+\alpha_0$ times
the $\sigma_n$-masses of the intervals from $1/(1+a_n)$ to
$(1\pm x)/(1+a_n)$. By \eqref{eq:weak}, exponential convergence of
$a_n$, and H\"older continuity of $K$, they converge uniformly at
an exponential rate in $m$ to the corresponding functions $B_\pm$
for $\sigma$ and $A_0^*$. The functions $B_\pm$ are H\"older and
strictly increasing. Passing to the limit in
$B_{\pm,m}((s_{m+1}/s_m)x)=\lambda_*^{-1} B_{\pm,m+1}(x)$ gives
\[
 B_\pm(\Lambda x)=\lambda_*^{-1}B_\pm(x)
                 =\Lambda^{D_b} B_\pm(x).
\]

Choose $0<u<x_0$ and on $\Lambda u\le x\le u$ define
\[
 L_\pm(\log(s_*x))=\frac{e_0 B_\pm(x)}{(s_*x)^{D_b}}.
\]
The endpoint values agree, so the periodic extensions are continuous
and positive. For small $r$ write $r=s_*\Lambda^m x$ with $x$ in
this interval. Then $r/s_m=x+O(\nu^m)$. The uniform exponential
estimate for $B_{\pm,m}$ and H\"older continuity of $B_\pm$ give
\eqref{eq:profiles}, since an exponential error in $m$ is
$O(r^\eta)$ for some $\eta>0$.

Finally, $\sigma$ is singular. Lemma~\ref{lem:glue} reduces the
limit pair to a single nontrivial break by a bi-Lipschitz coordinate
change, and \cite{DKh} applies. If either $L_\pm$ were constant,
the corresponding $B_\pm$ would be a positive multiple of $x^{D_b}$
on $[\Lambda u,u]$. This gives a nonzero absolutely continuous
restriction of $\sigma$, a contradiction. When $D_b=1$ the limit
values of $m_\pm(r)/r$ fill exactly the range of $L_\pm$.
\end{proof}

This completes the proof of Theorem~\ref{thm:C}.

\subsection{An explicit period-two computation}\label{sec:cubic}
We take $\rho=[0;\overline{1,2}]=\sqrt3-1$ and start the cycle at an
even level. Every $c>0$ occurs for this rotation number. For instance,
on $[0,1]$ use the lift $x\mapsto s+x/(c+(1-c)x)$ extended by degree
one. The derivatives at $1^-$ and $0^+$ are $c$ and $1/c$.
The translation number is continuous in $s$ and increases by one
under $s\mapsto s+1$, so a suitable $s$ exists.

\begin{theorem}\label{thm:cubic}
For this rotation number, $\Lambda$ is the unique root $t\in(0,1)$
of
\begin{equation}\label{eq:cubic}
 t^3-(2+c^{-1})t^2-(2+c)t+1=0 .
\end{equation}
The limiting length ratios, beginning with the even phase, are
\[
 X=\frac{c-t^2}{1+t},\qquad Y=\frac{c^{-1}-t}{2},
 \qquad XY=t .
\]
The local dimension is $D_b=\log(2+\sqrt3)/\log(1/t)$.
Put $t_0=2-\sqrt3$. For nontrivial breaks the three possibilities are
\[
 \begin{array}{c|c|l}
 \text{break size} &\text{dimension}&\text{one-sided quotients }m_\pm(r)/r\\ \hline
 0<c<t_0\ \text{or}\ c>1&D_b<1&\text{both tend to }+\infty\\
 c=t_0&D_b=1&\text{both oscillate between positive bounds}\\
 t_0<c<1&D_b>1&\text{both tend to }0 .
 \end{array}
\]
\end{theorem}
\begin{proof}
By Proposition~\ref{prop:phases} the two limit pairs have the form
\eqref{eq:canonical}. Denote their parameters by $(X,M,c)$ and
$(Y,N,c^{-1})$. Let $t=XY$. For a general step from $(a,M,C_0)$
to $(a',M',C_0^{-1})$ the new second branch is
\[
 -F_{a,M,C_0}(-a x)/a=\frac{-1+C_0x}{1+(M-1)ax}.
\]
Comparing with \eqref{eq:canonical} gives
$M'=C_0^{-1}(1+(M-1)aa')$. Thus
\[
 N=c^{-1}(1+(M-1)t),\quad M=c(1+(N-1)t),
 \qquad
 M=\frac{c+t}{1+t},\quad N=\frac{c^{-1}+t}{1+t}.
\]
The first height is one. Writing $F_1=F_{X,M,c}$,
the relation $F_1(-1)=-t$ gives $X=c-tM=(c-t^2)/(1+t)$.
For the second phase put $F_2=F_{Y,N,c^{-1}}$ and
$B_2=-F_2(-1)=(c^{-1}-Y)/N$. The height is two, so
$F_2(-B_2)=-t$. Clearing the denominator yields
\[
 Y+t=(c^{-1}-t(N-1))B_2=NB_2=c^{-1}-Y .
\]
This proves the expression for $Y$. Substitution into $XY=t$
gives \eqref{eq:cubic}. Its left-hand side decreases strictly on
$[0,1]$ and has opposite signs at the endpoints. The period matrix
$A(2)A(1)$ has trace $4$ and determinant $1$, proving the dimension
formula.

Write $p_c$ for the polynomial on the left of \eqref{eq:cubic}.
Since $t_0^2-4t_0+1=0$, we have $p_1(t_0)=0$ and
\[
 p_c(t_0)=p_c(t_0)-p_1(t_0)
         =-\frac{t_0}{c}(c-1)(c-t_0).
\]
By strict decrease, this expression has the sign of $t-t_0$.
The dimension formula and Theorem~\ref{thm:profiles} give all
three cases.
\end{proof}

\begin{table}[htb]
\centering
\caption{The two phases for $c=3/2$ and $\rho=\sqrt3-1$.
Values are rounded to six decimal places. The ratios in the final
column are exact.}\label{tab:phases}
\begin{tabular}{lcrrrrr}
\toprule
Phase & Height & $A_j^*$ & $P_0$ & $P_1$ & $P_2$ & $P_0/P_1$\\
\midrule
Even & 1 & 1.157424 & 0.536484 & 0.357656 & 0.472432 & $3/2$\\
Odd  & 2 & 0.211143 & 0.174333 & 0.261500 & 0.318447 & $2/3$\\
\bottomrule
\end{tabular}
\end{table}

In Table~\ref{tab:phases}, the even ratio $X$ exceeds one, although
the contraction over a full period is $t=0.2443815575\ldots$.
At this phase a short wait comes first in three out of five unequal
pairs in the limiting arclength law. The fraction is two out of
five at the other phase. Both fractions equal one half under
conditional invariant sampling.

\subsection*{Numerical checks}
The supplementary program uses rational interval arithmetic to
enclose the root of \eqref{eq:cubic} and verify each rounded entry of
Table~\ref{tab:phases}. A second calculation iterates the two limiting
pairs from $100\,003$ equally spaced midpoints per phase. The largest
absolute difference between the six resulting frequencies and the
unrounded probabilities is less than $7\cdot10^{-6}$.

For a separate check on a map outside the fractional-linear family,
the program uses the degree-one extension of
$T_s(x)=s+(4x+x^2+x^3)/6$ on $[0,1]$.
Here $D_-T_s(0)=3/2$ and $D_+T_s(0)=2/3$, giving $c=3/2$.
A bisection targeting $T_s^{q_{16}}(0)=p_{16}$ on the lift yields
$s\approx0.7987103146033767$. The forward-to-backward arc ratios at
levels $10,11,12$ are approximately $1.499627$, $0.666722$ and
$1.499904$. This finite calculation uses a rational approximant
and makes no assertion about the rotation number of the rounded
parameter.

\section*{Declarations}
\noindent\textbf{Funding.} This research received no specific grant.\\[3pt]
\textbf{Competing interests.} The authors declare no competing interests.\\[3pt]
\textbf{Data and code availability.} All numerical examples are specified
in Section~\ref{sec:cubic}. The supplementary program
\texttt{verify\_returns.py} uses only the Python standard library.

\end{document}